\documentclass[12pt]{article}
\usepackage[top=2.2cm, bottom=2.2cm, left=2.2cm, right=2.2cm]{geometry}
\usepackage{amsmath,amssymb,amsthm,mathtools}
\usepackage{microtype}
\usepackage{enumitem}
\usepackage{booktabs}
\usepackage[hidelinks]{hyperref}
\usepackage[nameinlink,capitalize]{cleveref}
\usepackage{xcolor}

\newtheorem{theorem}{Theorem}[section]
\newtheorem{lemma}[theorem]{Lemma}
\newtheorem{proposition}[theorem]{Proposition}
\newtheorem{corollary}[theorem]{Corollary}

\theoremstyle{definition}

\newtheorem{conjecture}[theorem]{Conjecture}

\theoremstyle{remark}

\title{Judicious $r$-partitions of $r$-graphs}
\author{Siwei Lin\footnote{Email: linsw0710@163.com},~~ Qinghou Zeng\footnote{Research partially supported by National Key R\&D Program of China (Grant No. 2023YFA1010202) and National Natural Science Foundation of China (Grant No. 12371342). Email: zengqh@fzu.edu.cn (Corresponding author)}\\
{\small Center for Discrete Mathematics, Fuzhou University, Fujian, 350003, China}}
\date{}
\begin{document}

\maketitle

\begin{abstract}
Bollob\'as and Thomason conjectured that every $r$-uniform hypergraph with $m$ edges admits an $r$-partition such that each class meets at least $rm/(2r-1)$ edges.
In this paper, we confirm their conjecture. Moreover, we prove that every weighted hypergraph with edges of size at least $k$ admits a $k$-partition such that each class meets edges of total weight at least $\sum_{e\in E(H)}w(e)\frac{|e|}{|e|+k-1}.$ Furthermore, for every integer \(r\ge16\), we construct \(r\)-uniform hypergraphs with arbitrarily many edges such that every \(r\)-partition has a class meeting at most
$\left(\frac12+\frac1{\sqrt{2r}}-\frac1{2r}\right)m$
edges. This disproves an asymptotic conjecture of Bollobás and Scott for every \(r\ge17\).
\end{abstract}

\section{Introduction}
Many classical graph and hypergraph partitioning problems concern the optimization of a single quantity. A fundamental example is the Max-Cut problem, which asks for a bipartition \(V(G)=V_1\cup V_2\) maximizing the number \(e(V_1,V_2)\) of crossing edges. Edwards \cite{Edwards73,Edwards75} proved that every graph with \(m\) edges has a cut satisfying
\[
e(V_1,V_2)\ge \frac m2+\frac{\sqrt{8m+1}-1}{8},
\]
and this bound is essentially sharp. Bollobás and Scott \cite{BS2002} extended this result to \(k\)-partitions, showing that every graph with \(m\) edges admits a partition \(V(G)=V_1\cup\cdots\cup V_k\) such that
\[
e(V_1,\ldots,V_k)\ge
\frac{k-1}{k}\left(m+\frac{\sqrt{8m+1}-1}{4}\right)-O(k),
\]
where \(e(V_1,\ldots,V_k)\) denotes the number of edges joining distinct classes.

In many applications, however, one seeks a partition that optimizes several quantities simultaneously. Such problems are known as judicious partitioning problems, following the terminology of Bollobás and Scott. A basic example is the bottleneck bipartition problem, posed by Entringer \cite{SS1994}, which asks for a bipartition \(V(G)=V_1\cup V_2\) minimizing \(\max\{e(V_1),e(V_2)\}\), where \(e(V_i)\) denotes the number of edges induced by \(V_i\). Bollobás and Scott \cite{BS1999} proved that every graph with \(m\) edges admits a bipartition such that each class contains at most
\[
\frac m4+\frac{\sqrt{8m+1}-1}{16}
\]
edges. This bound is sharp for complete graphs of odd order. They also studied the corresponding problem for hypergraphs \cite{BS1997}, proving that every \(3\)-uniform hypergraph with \(m\) edges admits a bipartition in which each class contains at most \(m/8+5m^{6/7}\) edges. More generally, they conjectured that every \(r\)-uniform hypergraph with \(m\) edges admits a bipartition in which each class contains at most \(m/2^r+o(m)\) edges. This conjecture remains open in general.

Another important direction in judicious partitioning is to find a partition in which every class meets a large number of edges. For a hypergraph \(H\) and a vertex set \(X\subseteq V(H)\), let \(d_H(X)\) denote the number of edges meeting \(X\), or the total weight of such edges when \(H\) is weighted. For an integer \(r\ge2\), define $b_r(H)=\max_{V(H)=V_1\sqcup\cdots\sqcup V_r}
\min_{1\le i\le r}d_H(V_i).$
In particular, \(b_r(H)\) measures the largest possible minimum number of edges met by a class in an \(r\)-partition. Bollobás and Thomason (see \cite{BRT1993,BS2000}) proposed the following conjecture.

\begin{conjecture}[Bollobás and Thomason (see \cite{BRT1993,BS2000})]\label{BT-Conj}
For every integer \(r\ge2\), every \(r\)-uniform hypergraph \(H\) with \(m\) edges satisfies
\[
b_r(H)\ge \frac{r}{2r-1}m.
\]
\end{conjecture}

For \(r=2\), the conjecture follows directly from the local optimality of a maximum cut. For \(r=3\), Bollobás and Scott \cite{BS2000} proved that \(b_3(H)\ge(5m-1)/9\), and Haslegrave \cite{Haslegrave2012} subsequently improved this bound to \(0.6m\), thereby confirming the conjecture. For general \(r\ge3\), Bollobás, Reed and Thomason \cite{BRT1993} established the lower bound \(\frac{1-1/e}{3}m\), which was later improved to \(\frac{rm}{3r-4}\) by Haslegrave \cite{Haslegrave2014}.

Bollobás and Scott \cite{BS2000} proposed a stronger asymptotic conjecture, predicting that the bound in Conjecture~\ref{BT-Conj} can be improved when the number of edges is sufficiently large.

\begin{conjecture}[Bollobás and Scott \cite{BS2000}]\label{BS-Conj}
For every fixed integer \(r\ge2\), every \(r\)-uniform hypergraph \(H\) with \(m\) edges satisfies
\[
b_r(H)\ge
\left(1-\left(1-\frac1r\right)^r-o(1)\right)m,
\]
where \(o(1)\to0\) as \(m\to\infty\).
\end{conjecture}

For \(r=3\), Ma and Yu \cite{MY2012} proved that \(b_3(H)\ge(0.65+o(1))m\), and Spink and Tiba \cite{ST2020} subsequently improved this to $b_3(H)\ge\frac{19}{27}m+O(m^{6/7})$,
thereby confirming Conjecture~\ref{BS-Conj} for \(r=3\). For \(r=4\), Lin and Zeng \cite{LZ2026} recently established $b_4(H)\ge\left(\frac{37}{64}-o(1)\right)m.$
For further results on judicious partitioning, we refer the reader to \cite{BS1993,BS1997,BS2010,HWY2016,HX2027,JMYY2019,LSSZ2019,MY2016,ST2020,XYY2010,XY2011,XY2014}.

In this paper, we first prove the following weighted extension of the Bollobás--Thomason conjecture.

\begin{theorem}\label{thm:main}
Let \(k\ge2\), and suppose that every edge of \(H\) has size at least \(k\). Then \(H\) admits a \(k\)-partition in which every class meets edges of total weight at least
\[
\sum_{e\in E(H)}w(e)\frac{|e|}{|e|+k-1}.
\]
\end{theorem}

Taking \(k=r\) immediately yields the Bollobás--Thomason conjecture.

\begin{corollary}\label{cor:BT}
Every \(r\)-uniform hypergraph of total edge weight \(m\) admits an \(r\)-partition in which every class meets edges of total weight at least \(rm/(2r-1)\).
\end{corollary}

On the other hand, we show that the Bollobás--Scott asymptotic conjecture fails for every \(r\ge17\), by constructing the following counterexamples.

\begin{theorem}\label{thm:main2}
For every integer \(r\ge16\), there exist \(r\)-uniform hypergraphs with arbitrarily many edges such that
\[
b_r(H)\le
\left(\frac12+\frac1{\sqrt{2r}}-\frac1{2r}\right)m.
\]
\end{theorem}

Since $\frac12+\frac1{\sqrt{2r}}-\frac1{2r}
<
1-\left(1-\frac1r\right)^r$ for every integer $r\ge17$,
Theorem~\ref{thm:main2} disproves Conjecture~\ref{BS-Conj} for every \(r\ge17\).

\section{Two inequalities for random orderings}

A family $\mathcal A\subseteq 2^U$ is increasing if $A\in\mathcal A$ and
$A\subseteq B\subseteq U$ imply $B\in\mathcal A$. For a uniform random
ordering of $U$, let $P_j$ be the set of the first $j$ elements, that is, the set of elements in the $j$-prefix of the ordering, including $P_0=\varnothing$. Put
\[
 L(\mathcal A)=\frac{1}{|U|+1}\sum_{j=0}^{|U|}\Pr(P_j\notin\mathcal A).
\]
Equivalently, choose uniformly at random an ordering \(\pi\) of \(U\), and then choose uniformly at random one of its \(|U|+1\) prefixes, including the empty and full prefixes. Let \(S\) be the set of elements in the chosen prefix. Then \(L(\mathcal A)=\Pr(S\notin\mathcal A)\).

In choosing one set from each of several families, disjointness means
that every two chosen sets have empty intersection. In particular,
more than one choice may be the empty set.

\begin{lemma}\label{lem:prefix}
Suppose $\mathcal F_1,\ldots,\mathcal F_k$ are increasing families on $U$.
If there are no pairwise disjoint sets $F_i\in\mathcal F_i$ for $1\le i\le k$,
then $\sum_{i=1}^k L(\mathcal F_i)\ge1$.
\end{lemma}

\begin{proof}
For two increasing families $\mathcal A,\mathcal B$, 
let 
$$\mathcal A\circ\mathcal B=\{S\subseteq U:\exists A\in \mathcal A,B\in \mathcal B\text{ with }A\cap B=\varnothing, \text{ such that }S\supseteq A\cup B\}.$$
We claim that
\begin{equation}\label{eq:subadd}
 L(\mathcal A\circ\mathcal B)\le L(\mathcal A)+L(\mathcal B).
\end{equation}
Count pairs \((\pi,S)\), where \(\pi\) is an ordering of \(U\) and \(S\) is the set of elements in a chosen prefix of \(\pi\), including the empty and full prefixes. Since \(\mathcal A\circ\mathcal B\subseteq\mathcal A\), it suffices to inject those pairs with \(S\in\mathcal A\setminus(\mathcal A\circ\mathcal B)\) into those with \(S\notin\mathcal B\).

Write the ordering \(\pi\) as \(XYZ\), where \(XY\) is the chosen prefix of \(\pi\) and \(X\) is its shortest prefix belonging to \(\mathcal A\). Here a block denotes its set of elements when used in a membership test. We have \(Y\notin\mathcal B\), since otherwise \(X\) and \(Y\) would be disjoint members of \(\mathcal A\) and \(\mathcal B\), respectively, implying \(S\in\mathcal A\circ\mathcal B\).
Change the ordering to \(\pi'=YXZ\) and mark \(Y\), keeping the order inside each block. This defines a map from \((\pi,S)\) to \((\pi',S')\), where \(S'\) is the set of elements in the marked prefix \(Y\).
On the other hand, to recover the original pair, remove the marked prefix \(Y\) from \(\pi'\). The shortest prefix of the remaining sequence \(XZ\) belonging to \(\mathcal A\) is exactly \(X\). Thus \(X\), and hence the original ordering \(\pi=XYZ\) and marked prefix \(XY\), are uniquely determined. The map is therefore injective, proving~\eqref{eq:subadd}.

For $k$ increasing families, we have $\sum_{i=1}^k L(\mathcal F_i)\ge L(\mathcal F_1\circ\dots\circ\mathcal F_k)$.
Since there are no pairwise disjoint set $F_i\in \mathcal F_i$ for $1\le i\le k$, we have $\mathcal F_1\circ\dots\circ\mathcal F_k=\varnothing$. Hence $\sum_{i=1}^k L(\mathcal F_i)\ge L(\varnothing)=1$, completing the proof.
\end{proof}

Let $E=\{v_1,\ldots,v_s\}$ be disjoint from $U$, and let
$\mathcal F_1,\ldots,\mathcal F_s$ be increasing families on $U$. Take a uniform
ordering of $U\cup E$. For each $i$, let $P_i^*$ consist of the
elements of $U$ preceding $v_i$. Define
\[
 A_i=\{P_i^*\notin\mathcal F_i\},\qquad
 p_i=\Pr(A_i)=L(\mathcal F_i),\qquad
 p=\frac1s\sum_{i=1}^s p_i .
\]
These events use a common ordering and can be dependent.

\begin{lemma}\label{lem:first}
For $s\ge2$,
\begin{equation*}\label{eq:union}
 \Pr\left(\bigcup_{i=1}^s A_i\right)
 \ge \frac{sp}{1+(s-1)p}.
\end{equation*}
\end{lemma}

\begin{proof}
If some $p_i=1$, the bound is immediate and strict when $p<1$.
Otherwise put
\[
 Z=\sum_{i=1}^s\frac{\mathbf1_{A_i}}{1-p_i},
 \qquad M=\mathbb E Z=\sum_{i=1}^s\frac{p_i}{1-p_i}.
\]
Expose the ordering successively, and stop when the first \(v_i\) for which \(A_i\) occurs is reached, or when all elements have been exposed. We first establish a conditional probability bound that holds after any initial segment of the ordering has been exposed, provided that \(v_j\) has not yet appeared.
Call the initial segment revealed so far the exposed history, denoted by $h$. Given any such history, the remaining ordering is uniformly random. 
We claim that, for every unexposed \(v_j\), the conditional probability of \(A_j\) is at most \(p_j\).
To see this, let \(C\) be the set of exposed elements of \(U\), and take an independent uniform ordering \(\sigma\) of \(U\cup E\). Let \(Q\) be the set of elements of \(U\) preceding \(v_j\) in \(\sigma\). Delete from \(\sigma\) all elements already exposed, and append the remaining ordering to the given history. This gives a uniformly random completion of the history, in which the set of elements of \(U\) preceding \(v_j\) is \(Q\cup C\).
Since \(\mathcal F_j\) is increasing, \(Q\cup C\notin\mathcal F_j\) implies \(Q\notin\mathcal F_j\). Hence
\[
\Pr(A_j\mid h)
=\Pr(Q\cup C\notin\mathcal F_j)
\le \Pr(Q\notin\mathcal F_j)
=p_j,
\]
as claimed.

Suppose that some \(A_i\) occurs, and let \(v_i\) be the first such vertex. Given the exposed history \(h\) at this stopping point, we have \(A_i\) and \(A_\ell^c\) for every previously exposed \(v_\ell\). For every unexposed \(v_j\), the conditional probability bound established above gives $\Pr(A_j\mid h)\le p_j.$
Consequently,
\[
\begin{aligned}
\mathbb E[Z\mid h]
\le \frac1{1-p_i}
+\sum_{j\ne i}\frac{p_j}{1-p_j}=1+M.
\end{aligned}
\]
If no \(A_i\) occurs, then all elements are exposed and \(Z=0\). Averaging over the stopping histories, we obtain
\[
\mathbb E Z
\le (1+M)\Pr\left(\bigcup_{i=1}^s A_i\right).
\]
Since \(\mathbb E Z=M\), it follows that
\[
\Pr\left(\bigcup_{i=1}^s A_i\right)
\ge \frac{M}{1+M}
\ge \frac{sp}{1+(s-1)p},
\]
where the last inequality follows from the convexity of \(x/(1-x)\) on \([0,1)\).
\end{proof}

\section{Finding the desired partition}

For an increasing family $\mathcal G\subseteq 2^V$ with $\varnothing\notin\mathcal G$,
let $\nu(\mathcal G)$ be the largest number of pairwise disjoint members.
Scan a uniform random ordering of $V$, starting with $I=\varnothing$.
On reaching $v$, add it to $I$ if $I\cup\{v\}\notin\mathcal G$.
The final set $I$ is outside $\mathcal G$.

\begin{lemma}\label{thm:greedy}
If $\nu(\mathcal G)<k$, then the random set $I$ defined as above satisfies that, for every fixed $E\subseteq V$ and $|E|=s\ge k$, 
\[
 \Pr(I\cap E\ne\varnothing)\ge\frac{s}{s+k-1} .
\]
\end{lemma}

\begin{proof}
Write $E=\{v_1,\ldots,v_s\}$ and $U=V\setminus E$. Define the families
\[
 \mathcal F_i=\{X\subseteq U:X\cup\{v_i\}\in\mathcal G\}.
\]
For any $k$ indices $i_1,\ldots,i_k$ there are no no pairwise disjoint sets $F_{i_j}\in\mathcal F_{i_j}$ for $1\le j\le k$. Otherwise adjoining the distinct $v_{i_j}$ would give $k$ disjoint members of $\mathcal G$, contradicting to $\nu(\mathcal G)<k$. 
By Lemma~\ref{lem:prefix}, we have $\sum_{j=1}^k L(\mathcal F_{i_j})\ge1$.
Put $p_i=L(\mathcal F_i)$ and $p=\frac 1s\sum_{i=1}^s p_i$.
Averaging over the $k$-subsets of indices gives $p\ge1/k$.

If $I$ misses $E$, then each $v_i$ was rejected.
For each $i$, let $P_i^*$ consist of the elements of $U$ preceding $v_i$ and $A_i$ be the event that $P_i^*\notin \mathcal F_i$.
Since when $v_i$ was rejected, the current set $I$ was a subset of $P_i^*$, then by monotonicity $P_i^*\cup\{v_i\}\in\mathcal G$.
So none of the events $A_i$ occurred. Lemma~\ref{lem:first} gives
\[
 \Pr(I\cap E\ne\varnothing)\ge
 \Pr\left(\bigcup_i A_i\right)\ge
 \frac{sp}{1+(s-1)p}\ge \frac{s}{s+k-1},
\]
as desired.
\end{proof}

\begin{proof}[\bf Proof of Theorem~\ref{thm:main}]
Write $T=\sum_e w(e)|e|/(|e|+k-1)$.
A partition into $k$ classes of degree at least $T$ exists exactly when the increasing family $\mathcal G=\{X:d_H(X)\ge T\}$ has $k$ disjoint members, since remaining vertices can be assigned arbitrarily. 
If $\nu(\mathcal G)<k$, the random set of Theorem~\ref{thm:greedy} satisfies $d_H(I)<T$ in every ordering.
On the other hand, the coverage identity gives
\begin{equation}\label{eq:coverage}
 \mathbb E d_H(I)=\sum_e w(e)\Pr(I\cap e\ne\varnothing)
          \ge\sum_e w(e)\frac{|e|}{|e|+k-1}=T,
\end{equation}
a contradiction. This proves the bound.
\end{proof}

\section{Counterexample of the Bollob\'as--Scott conjecture}
Let $A,Y$ be disjoint sets of sizes $n,N$. 
Construct an $r$-uniform hypergraph $H$ by setting $V(H)=A\cup Y$ and $E(H)=\{S\cup \{y\}:S\in\binom{A}{r-1},y\in Y\}$.
Write
$U_i=\frac{\binom{n-i}{r-1}}{\binom n{r-1}}$ and $m=e(H)=N\binom{n}{r-1}$.
Then for any subset $X\subseteq V(H)$ with $i=|X\cap A|$ and $p=|X\cap Y|/N$,  $X$ misses exactly $(1-p)U_im$ edges of $H$.

\begin{proposition}\label{prop:template}
Let $s\ge1$, $1<h\le r$, $n=(s+1)r-h$ and $Q=(1-1/h)U_s$.
Suppose $U_s>0$, $1-Q\ge(s+1)/h$, and $U_{s+1}\le Q$.
Then $b_r(H)/m=1-Q$ whenever $h$ divides $N$.
\end{proposition}

\begin{proof}
For $0\le i\le s$, the sequence $1/U_i$ is convex, since the successive ratios $(n-i)/(n-i-r+1)$ are increasing and $(n-i)/(n-i-r+1)>1$.
Thus $1-Q/U_i$ is concave. Moreover, note that $1-Q/U_i\ge(s+1-i)/h$ at $i=0,s$, so the same holds at every integer $0\le i\le s$.
Fix an $r$-partition of $V(H)$.
If every class missed less than $Qm$ edges, each class with $i\le s$ would have $p>(s+1-i)/h$. 
For $i>s$ we have $p\ge0\ge(s+1-i)/h$. 
Moreover, at least one class has $i\le s$ since $s=\lfloor n/r\rfloor$.
So summing would give $1>((s+1)r-n)/h=1$. 
Hence for any $r$-partition, there exists some class missing at least $Qm$ edges, that is, $b_r(H)/m\le 1-Q$.
For equality, use $h$ classes with $s$ vertices in $A$ and $N/h$ in $Y$, and $r-h$ classes with $s+1$ vertices in $A$.
\end{proof}
\begin{proof}[\bf Proof of Theorem~\ref{thm:main2}.]
    Take $s=1$ and $4\le h\le r$. Then $U_1=(r+1-h)/(2r-h)<1/2$ and $U_2/U_1=1-(r-1)/(2r-h-1)\le1/2<1-1/h$, so $U_1>0$, $Q\le1/2\le1-(s+1)/h$ and $U_2\le Q$, which means that the hypotheses of Proposition~\ref{prop:template} hold.
    Taking $h=\lfloor\sqrt{2r}\rfloor$ gives
    \begin{align*}
        \frac{b_r(H)}{m}
        &=1-\left(1-\frac1h\right)\frac{r+1-h}{2r-h}\\
        &=\frac12+\frac{1}{\sqrt{2r}}-\frac{1}{2r}+\frac{\sqrt{2r}-h}{2rh(2r-h)}\left((\sqrt{2r}-h)(r+\sqrt{2r}-1)-2r+2\sqrt{2r}\right).
    \end{align*}
    Since $(\sqrt{2r}-h)(r+\sqrt{2r}-1)-2r+2\sqrt{2r}\le 3\sqrt{2r}-r-1\le0$ by $r\ge16$, we have $\frac{b_r(H)}{m}\le\frac12+\frac{1}{\sqrt{2r}}-\frac{1}{2r}$, completing the proof.
\end{proof}

\section*{Declaration on the Use of AI}

The authors used ChatGPT 6.3 to assist in discussing proof strategies, checking proofs, and improving exposition.

\end{document}